\documentclass[11pt,a4paper]{article}
\usepackage[margin=1in]{geometry}
\usepackage{amsmath,amssymb,amsthm,mathtools}
\usepackage{microtype}
\usepackage{xcolor}
\usepackage[colorlinks=true,linkcolor=blue!55!black,citecolor=blue!55!black,urlcolor=blue!55!black]{hyperref}

\numberwithin{equation}{section}
\newtheorem{theorem}{Theorem}[section]
\newtheorem{lemma}[theorem]{Lemma}
\newtheorem{proposition}[theorem]{Proposition}
\newcommand{\R}{\mathbb R}
\renewcommand{\Cap}{\operatorname{Cap}_s}
\newcommand{\As}{\mathcal A}
\newcommand{\En}{\mathcal E_s}
\newcommand{\HH}{\mathcal H^{n-1}}
\newcommand{\dd}{\,\mathrm d}
\newcommand{\eps}{\varepsilon}
\newcommand{\X}{\mathcal X_s}
\newcommand{\om}{\omega_n}
\DeclareMathOperator{\diver}{div}

\title{The sharp quantitative fractional isocapacitary inequality}
\author{Keke Wang\textsuperscript{1} \qquad
	Jiaxin Liu\textsuperscript{2,*}\\[0.7em]
	{\small \textsuperscript{1}Xi'an Jiaotong University, Xi'an, China}\\
	{\small \href{mailto:kkwang@stu.xjtu.edu.cn}{\texttt{kkwang@stu.xjtu.edu.cn}}}\\[0.4em]
	{\small \textsuperscript{2}University of Bologna, Bologna, Italy}\\
	{\small \textsuperscript{*}Corresponding author:
		\href{mailto:jiaxin.liu2@studio.unibo.it}{\texttt{jiaxin.liu2@studio.unibo.it}}}}
\date{}

\begin{document}
	\maketitle
	
	\begin{abstract}
		We prove that, for every $n\geq2$ and $s\in(0,1)$, the normalized
		fractional capacity deficit of a closed set of positive finite volume
		controls the square of its Fraenkel asymmetry. This settles the optimal-exponent
		conjecture of Cinti, Ognibene and Ruffini. The proof uses horizontal level
		sets of the Caffarelli--Silvestre extension of the capacitary potential.
		A one-sided estimate for the variation of their distance from balls
		allows us to propagate the asymmetry along exterior averaging windows,
		with a constant independent of the diameter. Volume-preserving
		ellipsoids show that the exponent is optimal.
	\end{abstract}
	
	
	
	\section{Introduction}
	
	Balls minimize fractional capacity among closed sets of prescribed
	volume. We prove that the deficit in this inequality is bounded below
	by a constant times the square of the Fraenkel asymmetry, which measures
	the distance to a ball of the same volume.
	
	Fix $n\geq2$ and $s\in(0,1)$. For a closed set $E\subset\R^n$ we
	define its fractional capacity by
	\[
	\Cap(E)=\inf\left\{\En(f): f\in\dot H^s(\R^n),\
	\widetilde f\geq1\ \text{quasi-everywhere on }E\right\},
	\]
	where $\widetilde f$ denotes the quasi-continuous representative of
	$f$. We use the energy normalization
	\begin{equation}\label{eq:energy}
		\En(f)=\frac{1}{(2\pi)^n}\int_{\R^n}|\xi|^{2s}|\widehat f(\xi)|^2\dd\xi
		=\frac{c_{n,s}}2\iint_{\R^{2n}}
		\frac{|f(x)-f(y)|^2}{|x-y|^{n+2s}}\dd x\dd y .
	\end{equation}
	Here $\widehat f(\xi)=\int_{\R^n}e^{-ix\cdot\xi}f(x)\dd x$ and
	$c_{n,s}=4^s\Gamma(n/2+s)/(\pi^{n/2}|\Gamma(-s)|)$.
	The space $\dot H^s(\R^n)$ is the completion of $C_c^\infty(\R^n)$
	in the norm $\En^{1/2}$. It embeds into $L^{2_s^*}(\R^n)$ with
	$2_s^*=2n/(n-2s)$. We denote the associated bilinear form by
	$\En(f,g)$. For compact sets one may equivalently take the infimum
	over smooth compactly supported functions that are at least one
	in a neighborhood of the set \cite{COR,Landkof}.
	
	For $0<|E|<\infty$, let $r_E$ be the radius of a ball of volume $|E|$.
	The normalized capacity deficit and the Fraenkel asymmetry are
	\[
	\delta_s(E)=\frac{\Cap(E)}{\Cap(\overline B_{r_E})}-1,
	\qquad
	\As(E)=\inf_{a\in\R^n}\frac{|E\triangle B_{r_E}(a)|}{|E|}.
	\]
	Here and below $B_r$ denotes the ball of radius $r$ centered at the
	origin. The isocapacitary inequality gives $\delta_s(E)\geq0$.
	
	For Newtonian capacity in dimension $n\geq3$, Hall, Hayman and
	Weitsman \cite{HHW} conjectured a lower bound by a constant times
	$\As(E)^2$. Fusco, Maggi and Pratelli \cite{FMPCap} obtained a general
	bound with exponent $4$. De Philippis, Marini and Mukoseeva
	\cite{DPMM} reached the quadratic rate by adapting the selection
	principle to the capacitary problem. Mukoseeva \cite{Mukoseeva}
	subsequently established the sharp inequality for the classical
	$p$-capacity with $1<p<n$.
	
	For fractional capacity, Cinti, Ognibene and Ruffini
	\cite[Theorem~1.1]{COR} proved
	$\delta_s(E)\geq c(n,s)\As(E)^{3/s}$ by applying symmetrization to
	horizontal slices of the Caffarelli--Silvestre extension. They
	conjectured that the exponent could be lowered to $2$
	\cite[p.~3]{COR}. The following result proves this conjecture
	for the full range of fractional orders.
	
	\begin{theorem}\label{thm:main}
		For every $n\geq2$ and $s\in(0,1)$ there exists $c=c(n,s)>0$ such that
		every closed set $E\subset\R^n$ with $0<|E|<\infty$ satisfies
		\begin{equation}\label{eq:main}
			\delta_s(E)\geq c\,\As(E)^2 .
		\end{equation}
		For each fixed $n,s$ and each $p\in(0,2)$, the estimate with
		$\As(E)^p$ fails for every positive uniform constant, even among smooth
		convex sets of fixed volume.
	\end{theorem}
	
	\paragraph{Strategy of the proof.}
	Guerra, Machado and Ramos \cite{GMR} obtained sharp stability for the
	classical Saint--Venant inequality by following the asymmetry of
	individual level sets. Goldman, Novaga and Ruffini \cite{GNR} adapted
	this argument to fractional torsion and obtained the sharp fractional
	Faber--Krahn inequality, improving the exponent in the earlier estimate
	of Brasco, Cinti and Vita \cite{BCV}. They also proposed applying their
	method to fractional capacity.
	
	We use the horizontal rearrangement and weak vertical flux from
	\cite[Lemma~3.1 and Proposition~3.6]{GNR}. After normalizing to unit-ball
	volume, we rearrange the capacitary extension at each height. The
	deficit splits into the energy lost in rearrangement and the squared
	energy norm of the difference between the rearranged extension and
	the ball extension. Coarea expresses the rearrangement loss through
	the isoperimetric deficit and the oscillations of the horizontal
	gradient magnitude and vertical derivative along each level surface.
	
	The torsion argument in \cite[Theorem~3.10]{GNR} normalizes the moving
	average by the ball's radial speed at radii less than one. For capacity,
	this speed vanishes there at height zero. Indeed, the ball potential
	equals one throughout the ball. We therefore average over volume
	radii $\rho>1$, moving the interval outward as the height increases.
	Let $q(\rho,z)$ be the unnormalized Fraenkel asymmetry of the level
	set of volume $\om\rho^n$ at height $z$, where $\om=|B_1|$. The
	outward motion requires a bound on how fast $q$ can decrease with
	$\rho$. In Lemma~\ref{lem:negative} the divergence theorem gives
	\[
	(\partial_\rho q)_-\leq 2\bigl(\sqrt{D_H}+\sqrt{D_I}\bigr),
	\]
	where $D_H$ measures the oscillation of the horizontal gradient
	magnitude and $D_I$ is the isoperimetric contribution. The level-set
	energy identity in Proposition~\ref{prop:defect} controls the weighted
	integrals of these defects.
	
	For $\rho>1$ near one and small $z$, the ball's radial speed is
	comparable to $(\rho-1+z)^{s-1}$. This profile makes the flux estimate
	integrable in height. A Hardy estimate for the trace identifies
	the initial average up to an error of order $\sqrt D$, where $D$ is
	the capacity deficit in unit-ball volume. At heights bounded away
	from zero, the sharp quantitative
	isoperimetric inequality \cite{FMP} controls the averaged asymmetry.
	Comparing these bounds gives the desired estimate with a constant
	depending only on $n$ and $s$. Hence compact exhaustion suffices
	to pass to general closed sets of finite volume.
	
	\paragraph{Organization of the paper.}
	Sections~\ref{sec:potential} and~\ref{sec:levels} derive the level-set
	energy identity. Section~\ref{sec:distance} controls variations of
	the asymmetry, and Section~\ref{sec:profile} gives the ball profile
	and trace estimates. Section~\ref{sec:estimate} proves the stability
	bound, and Section~\ref{sec:optimality} proves its sharpness.
	Appendices~\ref{app:ball} and~\ref{app:extension} give the ball
	equilibrium measure and the normalization of the extended Riesz kernel.
	
	\section{Capacitary potentials and the energy deficit}\label{sec:potential}
	
	We first consider a compact set $K$ normalized by $|K|=\om$, where
	$B=B_1$ and $\om=|B|$. We abbreviate $\Cap(\overline B)$ by $\Cap(B)$
	and put $D=\Cap(K)-\Cap(B)$. Throughout the proof, $c$ and $C$ denote
	positive constants depending only on $n$ and $s$, except where their
	dependence is specified.
	
	\subsection{The potential and its extension}
	
	The admissible class for $K$ is nonempty and convex. It is also closed
	in $\dot H^s$, since a strongly convergent sequence has a subsequence
	converging quasi-everywhere to its limit \cite{Landkof}. The projection
	theorem gives a unique energy minimizer $u$. Truncation to $[0,1]$
	preserves admissibility and does not increase the energy in
	\eqref{eq:energy}. By uniqueness, $0\leq u\leq1$ quasi-everywhere in
	$\R^n$, and $u=1$ quasi-everywhere on $K$.
	
	For every nonnegative $\phi\in C_c^\infty(\R^n)$, the variation
	$u+\eps\phi$ is admissible for $\eps\geq0$. Differentiating the energy
	from the right at $\eps=0$ gives $\En(u,\phi)\geq0$. If $\phi$ is
	supported outside $K$, variations of either sign are admissible and
	$\En(u,\phi)=0$. Thus $\mu=(-\Delta)^s u$ is a positive measure supported
	on $K$. It is finite because $K$ is compact. With $\beta=n-2s$ and
	\[
	a_{n,s}=\frac{\Gamma(n/2-s)}{4^s\pi^{n/2}\Gamma(s)},
	\]
	we have the Riesz representation
	\begin{equation}\label{eq:riesz}
		u(x)=a_{n,s}\int_K |x-y|^{-\beta}\dd\mu(y).
	\end{equation}
	Indeed, the Riesz integral defines a locally integrable tempered
	distribution whose Fourier transform agrees with that of $u$ off the
	origin, by the fundamental solution formula. Their difference is
	therefore a polynomial. Since the integral decays at infinity and
	$u\in L^{2_s^*}$, this polynomial vanishes. In particular,
	\eqref{eq:riesz} holds pointwise for the smooth representative outside
	$K$. If $u(x)=1$ at some $x\notin K$, the integrand defining
	$(-\Delta)^s u(x)$ is nonnegative and is strictly positive for
	sufficiently large $|y|$, where $u(y)<1/2$. This contradicts
	$s$-harmonicity. Hence $\{u=1\}$ agrees with $K$ up to a null set.
	
	Let $U=\operatorname{Ext}_s u$ be the Caffarelli--Silvestre extension.
	Its Poisson kernel is
	\[
	P_z^{(s)}(x)=\frac{\Gamma(n/2+s)}{\pi^{n/2}\Gamma(s)}
	\frac{z^{2s}}{(|x|^2+z^2)^{(n+2s)/2}} .
	\]
	The approximate identity $P_z^{(s)}$ gives convergence of
	$U(\cdot,z)=P_z^{(s)}*u$ to $u$ in $L^{2_s^*}$ as $z\downarrow0$.
	The kernel identity in Appendix~\ref{app:extension} also yields
	\begin{equation}\label{eq:riesz-extension}
		U(x,z)=a_{n,s}\int_K (|x-y|^2+z^2)^{-\beta/2}\dd\mu(y),
		\qquad z>0 .
	\end{equation}
	The measure $\mu$ is nonzero, since $u=1$ almost everywhere on $K$.
	Differentiation in \eqref{eq:riesz-extension} therefore gives $U_z<0$
	for $z>0$. At each positive height the horizontal slice is positive,
	nonconstant and real analytic in $x$. Indeed, the kernel extends
	analytically in $x$ to a complex strip of width less than $z/2$.
	The slice tends to zero at infinity, uniformly on compact height
	intervals.
	
	Set $d_s=2^{2s-1}\Gamma(s)/\Gamma(1-s)$. We let $\X$ be the completion
	of smooth functions of compact support in the closed half-space in
	the homogeneous weighted norm
	\[
	\|V\|_{\X}^2=d_s\int_{\R^{n+1}_+} z^{1-2s}|\nabla V|^2\dd x\dd z .
	\]
	In the normalization \eqref{eq:energy},
	$\|\operatorname{Ext}_s f\|_{\X}^2=\En(f)$. The extension minimizes
	the weighted energy among functions with trace $f$. In particular,
	$\En(\operatorname{Tr}V)\leq\|V\|_{\X}^2$ \cite{CS}.
	
	\subsection{Splitting of the deficit}
	
	Let $U^*(\cdot,z)$ be the symmetric decreasing rearrangement of
	$U(\cdot,z)$, performed in the horizontal variables at each height.
	Write $U_B=\operatorname{Ext}_s u_B$ for the extension of the ball
	potential.
	
	\begin{lemma}\label{lem:splitting}
		The function $U^*$ belongs to $\X$, has trace $u^*$, and satisfies
		\begin{equation}\label{eq:splitting}
			D=\bigl(\|U\|_{\X}^2-\|U^*\|_{\X}^2\bigr)+\|U^*-U_B\|_{\X}^2,
			\qquad \|U^*\|_{\X}\leq\|U\|_{\X}.
		\end{equation}
	\end{lemma}
	
	\begin{proof}
		The horizontal estimate follows from the P\'olya--Szeg\H{o} inequality.
		For the vertical estimate, set $U_\eta=(U-\eta)_+$ for $\eta>0$.
		On any compact interval of positive heights, its slices are uniformly
		bounded and supported in a common ball. Their rearrangement is
		$U_\eta^*=(U^*-\eta)_+$. For every increment $h$ with $z+h>0$, the
		$L^2$ contraction of rearrangement gives
		\[
		\|U_\eta^*(\cdot,z+h)-U_\eta^*(\cdot,z)\|_2
		\leq\|U_\eta(\cdot,z+h)-U_\eta(\cdot,z)\|_2 .
		\]
		Divide by $|h|$ and use the difference quotient characterization of
		weak derivatives on compact height intervals. Squaring and integrating
		with weight $z^{1-2s}$ gives the vertical estimate. Together with the
		horizontal estimate it bounds the weighted gradient energy of
		$U_\eta^*$ by that of $U_\eta$. Local $L^2$ convergence and weak lower
		semicontinuity give the corresponding bound for $U^*$ as $\eta\downarrow0$.
		
		Choose $R\geq1$ with $K\subset B_R$. Formula \eqref{eq:riesz-extension}
		gives
		$U^*(x,z)\leq C_K(|x|+z)^{-\beta}$ for $|x|+z\geq4R$.
		Indeed, for $z\geq2R$ the kernel bounds the slice uniformly by
		$C_Kz^{-\beta}$. For $\rho\geq2R$, the bound $C_K\rho^{-\beta}$
		outside $B_\rho$ transfers to the rearranged slice by equimeasurability.
		Take a cutoff $\chi_L$ equal to one on $\{|(x,z)|\leq L\}$, supported
		in $\{|(x,z)|\leq2L\}$, and satisfying $|\nabla\chi_L|\leq C/L$.
		The weighted volume of the annulus where its gradient is supported
		is at most $CL^{n+2-2s}$. Therefore
		\[
		\int_{\R^{n+1}_+} z^{1-2s}|U^*\nabla\chi_L|^2\dd x\dd z
		\leq C_K L^{-2-2\beta}L^{n+2-2s}=C_K L^{-\beta}.
		\]
		The other cutoff error, $(1-\chi_L)\nabla U^*$, tends to zero in weighted
		$L^2$ because $\nabla U^*$ has finite weighted energy. For fixed $L$,
		even reflection followed by mollification approximates $\chi_L U^*$
		in the energy norm, by the usual density for the $A_2$ weight
		$|z|^{1-2s}$. Hence $U^*\in\X$.
		
		By $L^{2_s^*}$ contraction and convergence of the Poisson extension,
		$U^*(\cdot,z)\to u^*$ locally in $L^2$ as $z\downarrow0$. For any bounded
		horizontal set $S$ and $0<z_1<z_2$, the fundamental theorem of calculus
		in height and weighted Cauchy--Schwarz give
		\[
		\|U^*(\cdot,z_2)-U^*(\cdot,z_1)\|_{L^2(S)}^2
		\leq\left(\int_{z_1}^{z_2}z^{2s-1}\dd z\right)
		\int_{S\times(z_1,z_2)}z^{1-2s}|\partial_z U^*|^2\dd x\dd z .
		\]
		Applying this bound also to smooth approximations identifies the
		$L^2(S)$ limit at height zero with the $\X$ trace.
		
		By equimeasurability, the trace $u^*$ equals one almost everywhere on
		$B$. The equilibrium measure $\mu_B$ has a Lebesgue density that
		vanishes outside $B$, given in Appendix~\ref{app:ball}. For $V\in\X$
		with trace $f$, the minimizing property of the extension and
		$\mu_B=(-\Delta)^s u_B$ give
		\[
		\langle U_B,V\rangle_{\X}=\En(u_B,f)=\int_B\widetilde f\dd\mu_B .
		\]
		The last integral is the pairing of a finite-energy measure with
		the quasi-continuous representative \cite{Landkof}. Taking
		$V=U^*-U_B$ gives zero, since $u^*-u_B=0$ almost everywhere on $B$
		and $\mu_B$ is absolutely continuous there. The resulting orthogonality
		gives \eqref{eq:splitting} upon expanding $\|U^*\|_{\X}^2$.
	\end{proof}
	
	\section{Horizontal level sets}\label{sec:levels}
	
	For $z>0$ let $M(z)=\max_x U(x,z)$. The uniform bound on $|U_z|$
	over compact height intervals implies that $M$ is locally Lipschitz.
	For $0<t<M(z)$, set
	\[
	E_{t,z}=\{U(\cdot,z)>t\},\qquad m(t,z)=|E_{t,z}|,
	\qquad m(t,z)=\om\rho(t,z)^n .
	\]
	Write $t=t(\rho,z)$ for the inverse of $t\mapsto\rho(t,z)$ and put
	$E_{\rho,z}=E_{t(\rho,z),z}$. Then $t(\rho,z)=U^*(\rho e_1,z)$.
	At a pair $(t,z)$ for which $t$ is a regular value of $U(\cdot,z)$,
	we set $g=|\nabla_x U|$, $h=U_z$, $P=P(E_{t,z})$, and
	\[
	a=\int_{\partial E_{t,z}}\frac{1}{g}\dd\HH,\qquad
	b=\int_{\partial E_{t,z}}g\dd\HH,\qquad
	c=\int_{\partial E_{t,z}}\frac{h}{g}\dd\HH,\qquad
	e=\int_{\partial E_{t,z}}\frac{h^2}{g}\dd\HH .
	\]
	Set $P_\rho=n\om\rho^{n-1}$ and
	\[
	D_H=ab-P^2,\qquad D_I=P^2-P_\rho^2,\qquad D_V=ae-c^2 .
	\]
	These three quantities are nonnegative. In radius coordinates
	we evaluate them at $(t(\rho,z),z)$. We also write
	\[
	w=-t_\rho,\qquad t_B(\rho,z)=U_B(\rho e_1,z),\qquad v=t-t_B .
	\]
	
	\begin{lemma}\label{lem:coordinates}
		On $\mathcal D=\{(t,z):z>0,\ 0<t<M(z)\}$ one has
		$m,\rho\in W^{1,1}_{\mathrm{loc}}$ and
		\begin{equation}\label{eq:mder}
			m_t=-a,\qquad m_z=c,\qquad
			\rho_t=-a/P_\rho,\qquad \rho_z=c/P_\rho .
		\end{equation}
		The inverse $t(\rho,z)$ is locally Lipschitz at positive heights.
		The nonregular pairs form a null set in both coordinate systems, and
		almost everywhere
		\begin{equation}\label{eq:w}
			w=P_\rho/a,\qquad t_z=c/a .
		\end{equation}
	\end{lemma}
	
	\begin{proof}
		At each fixed height, analyticity and nonconstancy imply that the
		horizontal critical set and every level set have Lebesgue measure zero.
		The coarea formula gives
		$m(t_1,z)-m(t_2,z)=\int_{t_1}^{t_2}a(t,z)\dd t$.
		The decrease is strict, since every open subinterval of $(0,M(z))$
		has a nonempty open preimage. The slice is positive and tends to zero
		at infinity. Hence $m(t,z)$ increases to infinity as $t\downarrow0$,
		and tends to zero as $t\uparrow M(z)$ because the maximum level has
		measure zero. The inverse is therefore defined for every $\rho>0$.
		
		For a test function $\zeta\in C_c^\infty(\mathcal D)$ extended by zero,
		set $Z(x,z)=\int_0^{U(x,z)}\zeta(t,z)\dd t$. The support of $\zeta$
		is bounded away from $t=0$ and $z=0$. Since $U$ decays uniformly in
		$x$ over compact height intervals, $Z$ has compact support.
		Differentiation gives
		\[
		\partial_z Z
		=\int_0^{U(x,z)}\zeta_z(t,z)\dd t+U_z(x,z)\zeta(U(x,z),z).
		\]
		We integrate in $(x,z)$, applying Fubini to the first term and
		horizontal coarea to the second. Since the horizontal critical set
		has measure zero, we obtain
		$\int_{\mathcal D}m\,\zeta_z=-\int_{\mathcal D}c\,\zeta$.
		Coarea also bounds the local integrals of $a$ and $|c|$ by the
		integrals of $1$ and $|U_z|$ over bounded level strips. Therefore
		$m\in W^{1,1}_{\mathrm{loc}}$. On compact subsets of $\mathcal D$,
		$m$ is bounded away from zero. The Sobolev chain rule for
		$\om\rho^n=m$ gives the remaining identities in \eqref{eq:mder}.
		
		By Sard's theorem, the exceptional values at each height form a null
		set. Their images under $t\mapsto\rho(t,z)$ are also null, since this
		map is locally absolutely continuous. Fubini gives the full-measure
		assertion in both coordinate systems. On a compact height interval,
		let $G=\sup_{x,z}|\nabla_xU(x,z)|<\infty$. At regular pairs the
		isoperimetric inequality gives $a\geq P/G\geq P_\rho/G$. Integrating
		$-\rho_t\geq1/G$ shows that the inverse is $G$-Lipschitz in $\rho$.
		In $z$, it inherits the local $L^\infty$ modulus of $U$ by contraction
		of rearrangement. Near a regular pair, compactness of the level surface
		and positivity of $g$ on it allow the implicit function theorem to
		parametrize nearby levels as smooth normal graphs. Thus $m$ is smooth
		there. Differentiating $m(t(\rho,z),z)=\om\rho^n$ at fixed $z$ and at
		fixed $\rho$ gives $-a t_\rho=P_\rho$ and $-a t_z+c=0$, as required.
	\end{proof}
	
	\begin{proposition}[Level-set identity]\label{prop:defect}
		One has
		\begin{equation}\label{eq:defectidentity}
			D=d_s\int_0^\infty\!\!\int_0^\infty z^{1-2s}
			\left\{\frac{w^2}{P_\rho}(D_H+D_I+D_V)
			+P_\rho|\nabla v|^2\right\}\dd\rho\dd z .
		\end{equation}
	\end{proposition}
	
	\begin{proof}
		By horizontal coarea, the energy of a slice is $\int(b+e)\dd t$.
		Changing variables with $|\dd t|=w\dd\rho$ gives density
		$P_\rho(b+e)/a$ in $\rho$. By \eqref{eq:w}, the rearranged slice
		has density
		$P_\rho(t_\rho^2+t_z^2)=P_\rho(P_\rho^2+c^2)/a^2$.
		The difference is $w^2(D_H+D_I+D_V)/P_\rho$. The squared distance
		in \eqref{eq:splitting} has radial density $P_\rho|\nabla v|^2$.
		Integration in height with weight $d_s z^{1-2s}$ gives
		\eqref{eq:defectidentity}, the capacitary counterpart of
		\cite[Lemma~3.1]{GNR}.
	\end{proof}
	
	\section{Variation of the distance from balls}\label{sec:distance}
	
	For a measurable set $F$ of finite positive volume, let $\mathfrak a(F)$
	denote the unnormalized Fraenkel asymmetry. Set
	\[
	\mathfrak a(F)=\inf_{a\in\R^n}|F\triangle B_{r_F}(a)|,
	\qquad q(\rho,z)=\mathfrak a(E_{\rho,z}) .
	\]
	Comparing the distance to balls with a common center gives
	\begin{equation}\label{eq:qsetlip}
		|\mathfrak a(F)-\mathfrak a(G)|
		\leq|F\triangle G|+\big||F|-|G|\big|\leq2|F\triangle G|.
	\end{equation}
	For fixed $z$, the sets $E_{\rho,z}$ are nested in $\rho$. Hence
	\begin{equation}\label{eq:qlip}
		|q(\rho,z)-q(\rho',z)|\leq2\om|\rho^n-(\rho')^n|.
	\end{equation}
	
	\subsection{Horizontal variation}
	
	For a real number $b$, we write $b_-=\max\{-b,0\}$.
	
	\begin{lemma}\label{lem:negative}
		For almost every $(\rho,z)$ one has
		\[
		(q_\rho)_-\leq2\bigl(\sqrt{D_H}+\sqrt{D_I}\bigr).
		\]
		In particular, $(q_\rho)_-^2\leq8(D_H+D_I)$.
	\end{lemma}
	
	\begin{proof}
		Fix $z$ and suppress it from the notation on an interval of regular
		radii. The outward normal speed of $E_\rho$ is $V=w/g=P_\rho/(ag)$,
		with $\int_{\partial E_\rho}V\dd\HH=P_\rho$. Fix a center $a_0$ and
		write $X(x)=(x-a_0)/|x-a_0|$. To estimate the portion of $E_\rho$
		outside $B_\rho(a_0)$, consider
		\[
		F_\eps(\rho)=\int_{E_\rho}\eta_\eps(|x-a_0|-\rho)\dd x ,
		\]
		where $\eta_\eps$ is smooth and nondecreasing, equals zero on
		$(-\infty,0]$, and equals one on $[\eps,\infty)$. The integrand has
		$\rho$-derivative $-\eta_\eps'$, and
		$X\cdot\nabla_x\eta_\eps=\eta_\eps'$. Differentiating over the moving
		set and applying the divergence theorem therefore give
		\begin{align*}
			F_\eps'(\rho)
			&=\int_{\partial E_\rho}\eta_\eps V\dd\HH
			-\int_{E_\rho}X\cdot\nabla_x\eta_\eps\dd x\\
			&=\int_{\partial E_\rho}\eta_\eps(V-X\cdot\nu)\dd\HH
			+\int_{E_\rho}\eta_\eps\diver X\dd x\\
			&\geq-\int_{\partial E_\rho}|V-1|\dd\HH .
		\end{align*}
		The cutoff vanishes near $a_0$. The last inequality uses
		$\diver X=(n-1)/|x-a_0|\geq0$ and $X\cdot\nu\leq1$.
		For $\rho_1<\rho_2$ in the regular interval, integrate this bound and
		let $\eps\downarrow0$ by dominated convergence. Since
		$|E_\rho|=|B_\rho|$, the limit satisfies
		$2F_0(\rho)=|E_\rho\triangle B_\rho(a_0)|$. Hence, for every center,
		\[
		|E_{\rho_2}\triangle B_{\rho_2}(a_0)|
		\geq |E_{\rho_1}\triangle B_{\rho_1}(a_0)|
		-2\int_{\rho_1}^{\rho_2}\int_{\partial E_\rho}|V-1|
		\dd\HH\dd\rho .
		\]
		The error term is independent of the center. Taking the infimum
		over $a_0$ and differentiating the resulting inequality gives
		\[
		(q_\rho)_-\leq2\int_{\partial E_\rho}|V-1|\dd\HH .
		\]
		The derivative exists almost everywhere by \eqref{eq:qlip}, and the
		regular radii have full measure by Lemma~\ref{lem:coordinates}.
		
		The average normal speed is $\overline V=P_\rho/P\leq1$. Since
		$|V-\overline V|=\frac{P_\rho}{aP}\frac{|P-ag|}{g}$ and
		$\int_{\partial E_\rho}(P-ag)^2 g^{-1}\dd\HH=a(ab-P^2)$,
		Cauchy--Schwarz with respect to $g^{-1}\dd\HH$ gives
		\[
		\int_{\partial E_\rho}|V-\overline V|\dd\HH
		\leq\frac{P_\rho}{aP}
		\left(\int_{\partial E_\rho}\frac{(P-ag)^2}{g}\dd\HH\right)^{1/2}
		a^{1/2}
		=\frac{P_\rho}{P}\sqrt{D_H}.
		\]
		The triangle inequality adds at most
		$P(1-\overline V)=P-P_\rho\leq\sqrt{D_I}$, proving the claim.
	\end{proof}
	
	For $0<\ell<1/16$, set $\mathcal R=(1,1+\ell)\times(0,\ell)$.
	Since $\rho$ is bounded above and away from zero on $\mathcal R$,
	the sharp quantitative isoperimetric inequality \cite{FMP} gives
	$q^2\leq C D_I$ there. Combining Lemma~\ref{lem:negative} with
	\eqref{eq:defectidentity}, we obtain
	\begin{equation}\label{eq:horizontal-energy}
		\int_{\mathcal R}z^{1-2s}w^2\bigl(q^2+(q_\rho)_-^2\bigr)
		\dd\rho\dd z\leq CD .
	\end{equation}
	
	\subsection{Vertical variation}
	
	Fix $A>0$, and write
	\[
	Q_A(t,z)=\min\{\mathfrak a(E_{t,z}),A\},\qquad
	q_A(\rho,z)=\min\{q(\rho,z),A\},\qquad
	\mathcal Z=\partial_z+(c/a)\partial_t .
	\]
	The operator $\mathcal Z$ differentiates in the direction of increasing
	height at fixed volume radius. We use the vertical flux of
	\cite[Proposition~3.6]{GNR}. Here the strict decrease of the capacitary
	extension with height gives a direct proof of the Sobolev regularity
	needed for the change of variables.
	
	\begin{lemma}\label{lem:scalar}
		The function $Q_A$ is continuous and locally $W^{1,1}$ on $\mathcal D$.
		Its derivatives satisfy
		\begin{equation}\label{eq:scalarbounds}
			|(Q_A)_t|\leq2a,\qquad |(Q_A)_z|\leq2|c|,\qquad
			|\mathcal Z Q_A|^2\leq D_V\quad\text{almost everywhere}.
		\end{equation}
	\end{lemma}
	
	\begin{proof}
		On compact subsets of $\mathcal D$, the superlevel sets lie in a common
		ball. They vary continuously in $L^1$ by dominated convergence, since
		every level set has measure zero. For fixed $z$ the sets are nested
		in $t$, and for fixed $t$ they are nested in $z$ by $U_z<0$.
		For either family the symmetric difference has measure equal to the
		absolute difference of the volumes. Consequently \eqref{eq:qsetlip}
		and the absolutely continuous sections of $m$ from
		Lemma~\ref{lem:coordinates} give the first two estimates and
		$Q_A\in W^{1,1}_{\mathrm{loc}}(\mathcal D)$.
		
		At a regular pair, set $\kappa=c/a$ and vary $(t,z)$ along
		$(t+\eps\kappa,z+\eps)$. Write the displaced boundary point as
		$x+r_\eps(x)\nu(x)$. Differentiating
		$U(x+r_\eps(x)\nu(x),z+\eps)=t+\eps\kappa$ gives
		$-g\,\partial_\eps r_\eps|_{\eps=0}+h=\kappa$.
		The expansion $r_\eps=\eps(h-\kappa)/g+o(|\eps|)$ is uniform on the
		compact surface. The first variation of the volume is
		$\int_{\partial E_{t,z}}(h-\kappa)g^{-1}\dd\HH=c-\kappa a=0$.
		Integration in normal coordinates shows that the measure of the
		symmetric difference, divided by $|\eps|$, tends to the integral of
		$|h-\kappa|/g$. The volume of the reference ball changes by $o(|\eps|)$.
		Comparing with balls of a common center and applying Cauchy--Schwarz,
		we find
		\[
		|\mathcal Z Q_A|
		\leq \int_{\partial E_{t,z}} \frac{|h-c/a|}{g}\dd\HH
		\leq \left(a\int_{\partial E_{t,z}}
		\frac{|h-c/a|^2}{g}\dd\HH\right)^{1/2}
		=\sqrt{D_V}.
		\]
		The smooth deformation of the level surfaces gives local Lipschitz
		continuity of $Q_A$ on the open set of regular pairs. Thus the argument
		applies at almost every such pair.
	\end{proof}
	
	\begin{proposition}\label{prop:flux}
		Let $J_A(\rho,z)=w(\mathcal ZQ_A)(t(\rho,z),z)$. Then
		\begin{equation}\label{eq:Jenergy}
			\int_{\mathcal R}z^{1-2s}|J_A|^2\dd\rho\dd z\leq CD .
		\end{equation}
		If $w_B=-\partial_\rho t_B>0$ on $\mathcal R$, then on this rectangle
		\begin{equation}\label{eq:fluxnormalized}
			\partial_z\left(\frac{wq_A}{w_B}\right)
			=\frac{J_A}{w_B}
			-\partial_\rho\left(\frac{v_zq_A}{w_B}\right)
			+v_z\partial_\rho\left(\frac{q_A}{w_B}\right)
			+\frac{v_\rho q_A (w_B)_z}{w_B^2}
		\end{equation}
		in distributions.
	\end{proposition}
	
	\begin{proof}
		The bound $|J_A|^2\leq w^2D_V$ and \eqref{eq:defectidentity} give
		\eqref{eq:Jenergy}. For the flux identity, take
		$\varphi\in C_c^\infty(\mathcal R)$ and set
		$\psi(t,z)=\varphi(\rho(t,z),z)$. The function $\psi$ is bounded,
		belongs to $W^{1,1}$, and has compact support in $\mathcal D$.
		By the chain rule, $\psi_z=\varphi_z+(c/P_\rho)\varphi_\rho$,
		with the derivatives of $\varphi$ evaluated at $(\rho(t,z),z)$.
		Using the weak product rule in $z$ and substituting
		$|\dd t|=w\dd\rho$, we obtain
		\begin{align*}
			\int J_A\varphi
			&=\int (\mathcal ZQ_A)\psi
			=-\int Q_A\bigl(\varphi_z+(c/P_\rho)\varphi_\rho\bigr)
			+\int (c/a)(Q_A)_t\psi\\
			&=-\int wq_A\varphi_z-\int t_z\partial_\rho(q_A\varphi).
		\end{align*}
		The intermediate expressions are integrated in $(t,z)$, while the
		first and last are in $(\rho,z)$. At regular levels, the radial
		chain rule gives $(q_A)_\rho=-w(Q_A)_t$, and \eqref{eq:w} gives
		$cw/P_\rho=t_z$. In particular, the term with $(Q_A)_t$ becomes
		$-\int t_z (q_A)_\rho\varphi$. The radial change of variables preserves
		the nullity of the exceptional sets by Lemma~\ref{lem:coordinates}.
		The products in $(t,z)$ are integrable by \eqref{eq:scalarbounds}
		and \eqref{eq:mder}.
		
		Thus
		$\partial_z(wq_A)=J_A-\partial_\rho(t_zq_A)+t_z(q_A)_\rho$.
		Substituting $t_z=(t_B)_z+v_z$ combines the terms involving
		$(t_B)_z$ into $q_A(w_B)_z$. We divide by $w_B$ and differentiate
		the reciprocal in $z$ to obtain
		\[
		\partial_z\left(\frac{wq_A}{w_B}\right)
		=\frac{J_A}{w_B}
		+\frac{-\partial_\rho(v_zq_A)+v_z(q_A)_\rho}{w_B}
		+\frac{(w_B-w)q_A(w_B)_z}{w_B^2}.
		\]
		The radial product rule and $w_B-w=v_\rho$ give
		\eqref{eq:fluxnormalized}.
	\end{proof}
	
	\section{The ball profile and the trace at height zero}\label{sec:profile}
	
	\subsection{The exterior gradient of the ball potential}
	
	\begin{lemma}\label{lem:ball}
		There exists $\ell\in(0,1/16)$ depending only on $n,s$ such that on
		$\mathcal R=(1,1+\ell)\times(0,\ell)$
		\begin{equation}\label{eq:ballbounds}
			w_B\asymp(\rho-1+z)^{s-1},
			\qquad |\nabla w_B|\leq C(\rho-1+z)^{s-2}.
		\end{equation}
		The same bounds hold at $z=0$ for $1<\rho<1+\ell$.
	\end{lemma}
	
	\begin{proof}
		The equilibrium measure of the ball has density
		$k_{n,s}(1-|y|^2)^{-s}$ on $B$, with $k_{n,s}>0$ given in
		Appendix~\ref{app:ball}. Write
		$d=\rho-1$, $\delta=d+z$, and
		$R_y=(|\rho e_1-y|^2+z^2)^{1/2}$. By \eqref{eq:riesz-extension},
		\[
		w_B=a_{n,s}k_{n,s}\beta\int_B
		(\rho-y_1)(1-|y|^2)^{-s}R_y^{-\beta-2}\dd y .
		\]
		Near $e_1$, use the coordinates $y=(\sqrt{1-|\eta|^2}-h,\eta)$
		with $h>0$. In this chart $1-|y|^2\asymp h$ and
		$R_y^2\asymp (d+h)^2+|\eta|^2+z^2$. The contribution away from the
		chart is bounded. For $j=1,2$, integration in the tangential
		variable $\eta$ yields
		\[
		\int_B (1-|y|^2)^{-s}R_y^{-\beta-j}\dd y
		\leq C+C\int_0^{h_0}h^{-s}(h+\delta)^{2s-1-j}\dd h
		\leq C\delta^{s-j}.
		\]
		The last estimate follows by scaling $h$ by $\delta$, using $s<1$
		and $j>s$. The case $j=1$ bounds $w_B$ from above, and the case $j=2$
		bounds its first derivatives. For the lower bound, restrict the integral
		to $\delta<h<2\delta$ and $|\eta|<\delta$. There
		$R_y\asymp\delta$ and $\rho-y_1\geq\delta$, so the contribution is at
		least $c\delta^{s-1}$. We choose $\ell$ small enough that this region
		lies in the chart. At every fixed $\rho>1$ the integral is smooth up to
		$z=0$.
	\end{proof}
	
	\subsection{The limit at height zero}
	
	\begin{lemma}\label{lem:bottom}
		The trace $v_0(\rho)=u^*(\rho e_1)-u_B(\rho e_1)$ satisfies
		\begin{equation}\label{eq:hardy}
			\int_1^{1+\ell}\frac{|v_0(\rho)|^2}{(\rho-1)^{2s}}\dd\rho\leq CD .
		\end{equation}
		Moreover $v(\cdot,z)\to v_0$ in $L^2$ on compact intervals in
		$(1,1+\ell)$ and
		\begin{equation}\label{eq:corner}
			\lim_{(\rho,z)\to(1,0),\,z>0}q(\rho,z)=\om\As(K).
		\end{equation}
	\end{lemma}
	
	\begin{proof}
		By the Poisson formula and contraction of rearrangement, the horizontal
		slices converge to their traces in $L^{2_s^*}(\R^n)$. In radial
		coordinates this gives local $L^2$ convergence to $v_0$. Set
		$f=u^*-u_B$. Then $f=0$ almost everywhere on $B$ and
		$\En(f)\leq\|U^*-U_B\|_{\X}^2\leq D$. Retaining the interactions
		between $B$ and its complement in \eqref{eq:energy}, we get
		\[
		\En(f)\geq c_{n,s}\int_{\R^n\setminus B}|f(x)|^2
		\int_B |x-y|^{-n-2s}\dd y\,\dd x .
		\]
		For $1<|x|<1+\ell$, let $d=|x|-1$. The ball of radius $d/2$
		centered at $(1-d)x/|x|$ lies in $B$ and every point in it is within
		$3d$ of $x$. Therefore the inner integral is at least $c d^{-2s}$.
		Integrating in radial coordinates gives \eqref{eq:hardy}.
		
		By \eqref{eq:qlip} it suffices to prove \eqref{eq:corner} at $\rho=1$.
		Choose a continuity level $t\in(0,1)$ of the distribution of $u$.
		The sets $F_{t,z}=\{U(\cdot,z)>t\}$ converge in measure to $\{u>t\}$
		as $z\downarrow0$, since $U(\cdot,z)\to u$ in $L^{2_s^*}$ and
		$|\{u=t\}|=0$. Since $u=1$ almost everywhere on $K$, the set
		$\{u>t\}$ contains $K$ up to a null set. By nesting, either
		$E_{1,z}\subset F_{t,z}$, in which case
		$|E_{1,z}\setminus K|\leq|F_{t,z}\setminus K|$, or
		$F_{t,z}\subset E_{1,z}$, in which case
		$|K\setminus E_{1,z}|\leq|K\setminus F_{t,z}|$. The two parts of
		$E_{1,z}\triangle K$ have the same measure since $|E_{1,z}|=|K|$.
		Therefore
		\[
		\limsup_{z\downarrow0}|E_{1,z}\triangle K|
		\leq2|\{u>t\}\setminus K|.
		\]
		As $t\uparrow1$ through continuity levels, the right-hand side tends
		to zero because $u<1$ off $K$. Equation \eqref{eq:qsetlip} then gives
		\eqref{eq:corner}.
	\end{proof}
	
	\section{Proof of the quantitative inequality}\label{sec:estimate}
	
	\begin{proposition}\label{prop:compact}
		For every compact $K$ with $|K|=\om$,
		\[
		\om^2\As(K)^2\leq C\bigl(\Cap(K)-\Cap(B)\bigr).
		\]
	\end{proposition}
	
	\begin{proof}
		Set $A=\om\As(K)/2$ and suppose $A>0$, since the claim is immediate
		when $A=0$. Let $\ell$ be as in Lemma~\ref{lem:ball} and put
		$r_0=\ell/4$. Let $L_0$ be the Lipschitz constant in \eqref{eq:qlip}
		on $[1,1+\ell]$. Choose $K_0\geq\max\{1,8L_0,2\om/r_0\}$ and define
		$\tau=A/K_0$. Since $A\leq\om$, we have $\tau\leq r_0/2$.
		
		\smallskip
		\noindent\emph{Step 1. Averages on exterior windows.}
		We use the moving averages of \cite[Theorem~3.10]{GNR} on the
		exterior side of the unit radius. Fix a nonnegative
		$\chi\in C_c^\infty((1,2))$ with integral one. For $0<z<r_0$, set
		\[
		\lambda=z+\tau,\qquad I_z=(1+\lambda,1+2\lambda),\qquad
		b_\lambda=\frac{\rho-1}{\lambda},\qquad
		\phi(\rho,z)=\lambda^{-1}\chi(b_\lambda).
		\]
		Each window $I_z$ lies in the radial interval of $\mathcal R$.
		The average of the normalized quantity $wq_A/w_B$ over $I_z$ is
		\[
		H(z)=\int_{I_z}\frac{wq_A}{w_B}\phi\dd\rho .
		\]
		On $I_z$, we have $\rho-1+z\asymp\lambda$. Lemma~\ref{lem:ball}
		and the definition of $\phi$ give
		\begin{equation}\label{eq:window}
			w_B\asymp\lambda^{s-1},\qquad
			\frac{|\nabla w_B|}{w_B}\leq C\lambda^{-1},\qquad
			|\phi|\leq C\lambda^{-1},\qquad |\nabla\phi|\leq C\lambda^{-2}.
		\end{equation}
		Changing variables by $\rho=1+\lambda b_\lambda$ gives
		$\int\phi\dd\rho=1$. Moreover, $(b_\lambda)_z=-b_\lambda/\lambda$ and
		$(b_\lambda)_\rho=1/\lambda$, so
		$\phi_z=-\partial_\rho(b_\lambda\phi)$.
		
		Test \eqref{eq:fluxnormalized} with $\phi(\rho,z)\vartheta(z)$, where
		$\vartheta\in C_c^\infty((0,r_0))$. This product is compactly
		supported in $\mathcal R$. The contribution from differentiating
		the window is
		\begin{align*}
			\int_{I_z}\frac{wq_A}{w_B}\phi_z\dd\rho
			&=\int_{I_z} b_\lambda(q_A)_\rho\phi\dd\rho
			+\int_{I_z}\frac{v_\rho q_A}{w_B}
			\partial_\rho(b_\lambda\phi)\dd\rho\\
			&=\int_{I_z}b_\lambda\frac{w}{w_B}(q_A)_\rho\phi\dd\rho
			+\int_{I_z}\frac{v_\rho}{w_B}
			\partial_\rho(b_\lambda q_A\phi)\dd\rho .
		\end{align*}
		The first line uses integration by parts, and the second uses
		$1=w/w_B+v_\rho/w_B$. Adding the terms from \eqref{eq:fluxnormalized}
		and integrating the radial divergence by parts, we find
		\begin{align}
			H'(z)
			&=\int_{I_z}\bigl(J_A+b_\lambda w(q_A)_\rho\bigr)
			\frac{\phi}{w_B}\dd\rho
			+\int_{I_z}v_z\partial_\rho(q_A\phi/w_B)\dd\rho\notag\\
			&\quad+\int_{I_z}v_\rho\left(
			\frac{q_A(w_B)_z\phi}{w_B^2}
			+\frac{\partial_\rho(b_\lambda q_A\phi)}{w_B}
			\right)\dd\rho .\label{eq:Hderivative}
		\end{align}
		The right-hand side is locally integrable in $z$. Therefore $H$
		has a locally absolutely continuous representative.
		
		\smallskip
		\noindent\emph{Step 2. A lower bound for the derivative.}
		Define
		\[
		F(z)^2=\int_{I_z}\bigl(|J_A|^2+w^2(q_\rho)_-^2+|\nabla v|^2\bigr)
		\dd\rho .
		\]
		The factors $w,\phi,b_\lambda$ are nonnegative. Since
		$((q_A)_\rho)_-\leq(q_\rho)_-$, the first integral in
		\eqref{eq:Hderivative} is bounded below by
		\[
		-C\lambda^{-s}\int_{I_z}\bigl(|J_A|+w(q_\rho)_-\bigr)\dd\rho
		\geq -C\lambda^{1/2-s}F(z).
		\]
		For the coefficients of $v_z$ and $v_\rho$, \eqref{eq:window} yields
		$|\phi/w_B|\leq C\lambda^{-s}$ and
		$|\nabla(\phi/w_B)|\leq C\lambda^{-1-s}$. We use $q_A\leq A$,
		$|(q_A)_\rho|\leq L_0$, and $(b_\lambda)_\rho=1/\lambda$ to bound each
		coefficient by $C(L_0\lambda^{-s}+A\lambda^{-1-s})\leq C\lambda^{-s}$,
		since $A/\lambda\leq K_0$. Cauchy--Schwarz on the interval of length
		$\lambda$ therefore gives the same lower bound for the remaining
		integrals. We obtain
		\[
		H'(z)\geq-C\lambda^{1/2-s}F(z),\qquad
		\int_0^{r_0}z^{1-2s}F(z)^2\dd z\leq CD .
		\]
		The integral bound uses \eqref{eq:defectidentity},
		\eqref{eq:horizontal-energy}, and \eqref{eq:Jenergy}. For every
		$s\in(0,1)$ we also have
		\[
		\int_0^{r_0}z^{2s-1}(z+\tau)^{1-2s}\dd z\leq C_s r_0.
		\]
		Indeed, the integrand is bounded for $z\geq\tau$, and the substitution
		$z=\tau y$ bounds its integral over $(0,\tau)$ by $C_s\tau$.
		Integrating the lower bound for $H'$ and applying Cauchy--Schwarz
		with weight $z^{1-2s}$ gives
		\begin{equation}\label{eq:propagate}
			H(\eps)\leq H(z)+C\sqrt D,\qquad 0<\eps<z<r_0 .
		\end{equation}
		
		\smallskip
		\noindent\emph{Step 3. The averages at zero and positive heights.}
		By \eqref{eq:corner}, $q(1,z)\to2A$ as $z\downarrow0$. On $I_z$ the
		lateral Lipschitz estimate gives $q(\rho,z)\geq q(1,z)-2L_0(\tau+z)$.
		Since $2L_0\tau\leq A/4$, we have $q_A=A$ throughout $I_z$ for all
		sufficiently small $z>0$. Using $w=w_B-v_\rho$ and integrating by
		parts in $\rho$, we obtain
		\[
		H(z)=A+A\int v(\rho,z)\partial_\rho(\phi/w_B)\dd\rho .
		\]
		This expression is continuous at small positive heights and hence
		agrees there with the absolutely continuous representative of $H$.
		On a fixed radial interval containing those windows and bounded away
		from $1$, the coefficients converge smoothly as $z\downarrow0$.
		By Lemma~\ref{lem:bottom}, $v(\cdot,z)$ converges to $v_0$ in $L^2$
		on that interval. Thus $H(0)=\lim_{z\downarrow0}H(z)$ exists. The
		window bounds at $z=0$ and \eqref{eq:hardy} give
		\begin{align}
			|H(0)-A|
			&\leq CA\tau^{-1-s}\int_{1+\tau}^{1+2\tau}|v_0(\rho)|\dd\rho\notag\\
			&\leq CA\tau^{-1-s}
			\left(\int_1^{1+\ell}\frac{|v_0(\rho)|^2}{(\rho-1)^{2s}}\dd\rho\right)^{1/2}
			\left(\int_{1+\tau}^{1+2\tau}(\rho-1)^{2s}\dd\rho\right)^{1/2}\notag\\
			&\leq CA\tau^{-1/2}\sqrt D
			\leq C\sqrt D .\label{eq:Hbottom}
		\end{align}
		The last line uses $A\tau^{-1/2}=\sqrt{K_0A}$ and $A\leq\om$.
		
		For $r_0/2<z<r_0$, the window scale, $w_B$, and the height weight
		are bounded above and below by positive constants depending only on
		$n$ and $s$. Using $q_A\leq q$, we apply Cauchy--Schwarz and
		\eqref{eq:horizontal-energy} to obtain
		\[
		\int_{r_0/2}^{r_0}H(z)\dd z
		\leq C\left(\int_{\mathcal R}z^{1-2s}w^2q^2\dd\rho\dd z\right)^{1/2}
		\leq C\sqrt D .
		\]
		Passing to the limit $\eps\downarrow0$ in \eqref{eq:propagate} and
		averaging over this height interval bounds $H(0)$ by $C\sqrt D$.
		Together with \eqref{eq:Hbottom}, this yields $A\leq C\sqrt D$.
	\end{proof}
	
	\begin{proof}[Proof of \eqref{eq:main}]
		For $r>0$, set $f_r(x)=f(x/r)$. Changing both variables in the
		Gagliardo form in \eqref{eq:energy} gives $\En(f_r)=r^{n-2s}\En(f)$.
		Rescaling admissible functions in both directions gives
		$\Cap(rK)=r^{n-2s}\Cap(K)$. Since Fraenkel asymmetry is invariant under
		this scaling, Proposition~\ref{prop:compact} yields \eqref{eq:main}
		for every compact set of positive volume.
		
		For a closed set $E$, put $K_R=E\cap\overline B_R$. Then
		$|K_R|\to|E|$, so $K_R$ has positive volume for all sufficiently
		large $R$. By \eqref{eq:qsetlip}, $\As(K_R)\to\As(E)$. Monotonicity
		and the compact estimate give
		\[
		\Cap(E)\geq \Cap(K_R)
		\geq\Cap(B)\left(\frac{|K_R|}{\om}\right)^{(n-2s)/n}
		\bigl(1+c\As(K_R)^2\bigr).
		\]
		Letting $R\to\infty$ proves \eqref{eq:main}.
	\end{proof}
	
	\section{Optimality of the exponent}\label{sec:optimality}
	
	Let $L_\eps=\operatorname{diag}(e^\eps,e^{-\eps},1,\ldots,1)$ and
	$K_\eps=L_\eps\overline B$. Since $\det L_\eps=1$, the ellipsoids
	have volume $\om$. The function $f_\eps=u_B\circ L_\eps^{-1}$
	is an admissible competitor for $\Cap(K_\eps)$. Changing variables
	in the Fourier expression in \eqref{eq:energy} and using radiality
	of $u_B$, we obtain
	\[
	\frac{\En(f_\eps)}{\Cap(B)}
	=\frac{1}{|S^{n-1}|}\int_{S^{n-1}}
	|L_\eps^{-T}\theta|^{2s}\dd\HH(\theta)
	=1+\frac{4s(n+2s)}{n(n+2)}\eps^2+O(\eps^4).
	\]
	Indeed, $|L_\eps^{-T}\theta|^2
	=1+2\eps(\theta_2^2-\theta_1^2)
	+2\eps^2(\theta_1^2+\theta_2^2)+O(\eps^3)$.
	The spherical averages of $\theta_i^2$ and
	$(\theta_1^2-\theta_2^2)^2$ are $1/n$ and $4/[n(n+2)]$,
	respectively. The integral is smooth and even in $\eps$, which gives
	the fourth-order remainder. The Fourier change of variables is valid
	in the homogeneous energy space by density. Hence
	$0\leq\delta_s(K_\eps)\leq C\eps^2$.
	
	The centered ball maximizes overlap with $K_\eps$. Indeed, for
	centrally symmetric convex bodies $C_1,C_2$ centered at the origin,
	$F_a=C_1\cap(C_2+a)$ and $F_{-a}$ have the same measure, and
	$(F_a+F_{-a})/2\subset C_1\cap C_2$ by convexity. For $|F_a|>0$
	the Brunn--Minkowski inequality implies $|F_a|\leq|C_1\cap C_2|$.
	The radial function of $K_\eps$ is
	\[
	r_\eps(\theta)=1+\eps(\theta_1^2-\theta_2^2)+O(\eps^2).
	\]
	Consequently
	\[
	\om\As(K_\eps)=|K_\eps\triangle B|
	=|\eps|\int_{S^{n-1}}|\theta_1^2-\theta_2^2|\dd\HH(\theta)
	+O(\eps^2).
	\]
	The integral is positive for $n\geq2$. Therefore an estimate of
	the form $\delta_s(K_\eps)\geq c\As(K_\eps)^p$ with $0<p<2$ and
	$c>0$ would give $c'|\eps|^p\leq C\eps^2$ for all sufficiently small
	$|\eps|$, a contradiction. This proves the optimality assertion
	in Theorem~\ref{thm:main}.
	
	\appendix
	\section{The equilibrium measure of the ball}\label{app:ball}
	
	We compute the ball equilibrium density in the normalization of
	\eqref{eq:energy}. The integral to evaluate is
	\begin{equation}\label{eq:rieszball}
		\int_B\frac{(1-|y|^2)^{-s}}{|x-y|^{n-2s}}\dd y
		=\frac{\pi^{n/2}\Gamma(s)\Gamma(1-s)}{\Gamma(n/2)}
		\qquad (|x|\leq1).
	\end{equation}
	For $0<|x|<1$, let $T$ be the inversion in the sphere centered at
	$x/|x|^2$ with squared radius $(1-|x|^2)/|x|^2$. It preserves $B$,
	interchanges $x$ and $0$, and has conformal factor
	\[
	\lambda(y)=\frac{1-|x|^2}{1-2x\cdot y+|x|^2|y|^2}.
	\]
	Under $T$, the distance $|y-v|$ is multiplied by
	$\sqrt{\lambda(y)\lambda(v)}$, the boundary factor $1-|y|^2$ by
	$\lambda(y)$, and the volume element by $\lambda(y)^n$. With $v=0$
	we have $T(v)=x$ and $\lambda(0)=1-|x|^2$. Therefore the transformed
	integrand is
	\[
	\frac{\lambda(y)^{n-s-(n-2s)/2}}{\lambda(0)^{(n-2s)/2}}
	\frac{(1-|y|^2)^{-s}}{|y|^{n-2s}}
	=
	\frac{(1-|x|^2)^s}{(1-2x\cdot y+|x|^2|y|^2)^{n/2}}
	\frac{(1-|y|^2)^{-s}}{|y|^{n-2s}} .
	\]
	In polar coordinates $y=r\theta$, the unit mass of the classical
	Poisson kernel gives $|S^{n-1}|/(1-r^2|x|^2)$ for the angular
	integral of $(1-2x\cdot y+|x|^2|y|^2)^{-n/2}$. Setting $t=r^2$
	in the remaining integral gives
	\[
	\frac{|S^{n-1}|}{2}(1-|x|^2)^s
	\int_0^1 \frac{t^{s-1}(1-t)^{-s}}{1-|x|^2t}\dd t
	=\frac{|S^{n-1}|}{2}\mathrm B(s,1-s).
	\]
	Expanding $(1-|x|^2t)^{-1}$ and integrating its nonnegative series
	gives the last equality. At $x=0$ direct polar integration gives
	the same value. By rotational symmetry it suffices on $\partial B$
	to take $x=e_1$. Use $y=e_1+r\theta$ with $\theta_1<0$ and
	$0<r<-2\theta_1$. The radial integral is
	$\int_0^{-2\theta_1}r^{s-1}(-2\theta_1-r)^{-s}\dd r=\mathrm B(s,1-s)$,
	and the angular integral is over a hemisphere.
	
	It follows from \eqref{eq:rieszball} that the measure
	\[
	\dd\mu_B(y)=k_{n,s}(1-|y|^2)^{-s}\mathbf 1_B(y)\dd y,
	\qquad
	k_{n,s}=\frac{4^s\Gamma(n/2)}
	{\Gamma(n/2-s)\Gamma(1-s)}
	\]
	has Riesz potential equal to one on $\overline B$.
	The potential is continuous on the exterior. By radiality and
	monotone convergence of the kernel along each exterior ray, it tends
	to one at the boundary. Equation \eqref{eq:rieszball} also gives
	finite Riesz energy of $\mu_B$. The dual energy identity implies
	that its potential belongs to $\dot H^s$ and has energy $\mu_B(B)$.
	For any admissible $f$, we have
	$\En(u_B,f)=\int\widetilde f\dd\mu_B\geq\mu_B(B)$.
	Hence Cauchy--Schwarz identifies the potential as the minimizer.
	Integrating the density gives
	\[
	\Cap(B)=\mu_B(B)=\frac{4^s\pi^{n/2}\Gamma(n/2)}
	{\Gamma(n/2-s)\Gamma(n/2+1-s)}.
	\]
	
	\section{The extended Riesz kernel and its normalization}
	\label{app:extension}
	
	Let $\Phi_z(x)=a_{n,s}(|x|^2+z^2)^{-(n-2s)/2}$ and define
	\[
	\varphi_s(t)=\frac1{\Gamma(s)}\int_0^\infty
	r^{s-1}e^{-r-t^2/(4r)}\dd r .
	\]
	Using the gamma integral for each negative power of $|x|^2+z^2$
	and $\widehat{e^{-r|x|^2}}(\xi)=(\pi/r)^{n/2}e^{-|\xi|^2/(4r)}$,
	we obtain
	\begin{align*}
		\widehat{P_z^{(s)}}(\xi)
		&=\frac{z^{2s}}{\Gamma(s)}
		\int_0^\infty r^{s-1}e^{-rz^2-|\xi|^2/(4r)}\dd r
		=\varphi_s(z|\xi|),\\
		\widehat{\Phi_z}(\xi)
		&=\frac{1}{4^s\Gamma(s)}
		\int_0^\infty r^{-s-1}e^{-rz^2-|\xi|^2/(4r)}\dd r
		=|\xi|^{-2s}\varphi_s(z|\xi|).
	\end{align*}
	The changes of variables are $v=rz^2$ in the first integral and
	$v=|\xi|^2/(4r)$ in the second. The latter Fourier identity holds in
	tempered distributions, since $|\xi|^{-2s}$ is locally integrable
	for $n>2s$. Let $\mu_\eps$ be the convolution of $\mu$ with a
	smooth compactly supported approximate identity. Dominated
	convergence for the Fourier multipliers gives
	$\mu_\eps\to\mu$ in $\dot H^{-s}$. The corresponding Poisson
	extensions converge in $\X$, and the Riesz integrals converge
	locally uniformly at positive heights by smoothness of $\Phi_z$.
	Applying the Fourier identities to $\mu_\eps$ and taking the limit
	gives \eqref{eq:riesz-extension}.
	
	Dominated convergence gives $\varphi_s(0)=1$. For $t>0$ we differentiate
	under the integral to find
	\[
	\varphi_s''(t)+\frac{1-2s}{t}\varphi_s'(t)-\varphi_s(t)
	=\frac1{\Gamma(s)}\int_0^\infty
	\partial_r\!\left(r^{s-1}e^{-r-t^2/(4r)}\right)\dd r=0 .
	\]
	In the first derivative, the substitution $v=t^2/(4r)$ gives
	\[
	-t^{1-2s}\varphi_s'(t)
	=\frac{2^{1-2s}}{\Gamma(s)}\int_0^\infty
	v^{-s}e^{-v-t^2/(4v)}\dd v
	\longrightarrow d_s^{-1}
	\qquad\text{as }t\downarrow0.
	\]
	Multiplying the differential equation by $t^{1-2s}\varphi_s$ and
	integrating by parts gives the weighted energy. The boundary term
	at infinity vanishes by exponential decay from the integral
	representation. At zero the preceding limit gives the boundary
	term, and hence
	\[
	\int_0^\infty t^{1-2s}
	\bigl(|\varphi_s'|^2+|\varphi_s|^2\bigr)\dd t=d_s^{-1}.
	\]
	Plancherel's theorem with the substitution $t=z|\xi|$ yields
	$\|\operatorname{Ext}_s f\|_{\X}^2=\En(f)$, first for smooth compactly
	supported $f$ and then by completion. The differential equation
	also implies that $\varphi_s$ minimizes the one-dimensional
	weighted energy with boundary value one at zero. Indeed, integration
	by parts makes the mixed energy term vanish against any zero-trace
	variation. Applying this at each frequency gives the minimizing
	property of the extension and the trace inequality used in
	Section~\ref{sec:potential}.
	
	\section*{Declarations}
	
	\subsection*{Ethical Approval}
	Not applicable.
	
	\subsection*{Funding}
	Not applicable. This research received no funding.
	
	\subsection*{Availability of data and materials}
	Not applicable. No datasets were generated or analyzed for this theoretical study.
	
	\paragraph{Competing interests.}
	The authors declare no competing interests.
	
	\paragraph{Use of generative AI and proof development.}
	We used ChatGPT (OpenAI) to explore proof strategies, draft and polish
	parts of the exposition, check steps of the argument for possible gaps,
	and assist with the Lean formalization.
	The proof draws on the horizontal rearrangement and weak vertical
	flux used by Goldman, Novaga and Ruffini \cite{GNR} for fractional
	torsion. In adapting this method to capacity, we observed that the
	trace of the ball's capacitary potential is constant on the ball.
	The radial speed consequently vanishes at height zero in the region
	used for the interior normalization in the torsion argument. We
	therefore place the moving averaging interval at volume radii
	$\rho>1$. The exterior estimate $w_B\asymp(\rho-1+z)^{s-1}$ in
	Lemma~\ref{lem:ball} is used to normalize the weak flux. The one-sided
	estimate in Lemma~\ref{lem:negative} bounds the loss of asymmetry as
	the interval moves outward. Both authors take full
	responsibility for the proofs throughout the article and for the final text.
	
	\paragraph{Lean 4 verification.}
	The mathematical proof was formalized and checked by the Lean 4 kernel
	using Lean~4.24.0 and Mathlib~v4.24.0. The formalization covers the main
	stability theorem, the optimality of the exponent, and the supporting
	analytic and geometric results in the text and appendices.

\end{document}